\documentclass[12pt]{amsart}

\usepackage{amsfonts,amssymb,amsmath}
\usepackage{graphicx}
\usepackage{psfrag}
\usepackage{color,xcolor}
\usepackage{verbatim}
\usepackage{epstopdf}
\usepackage[normalem]{ulem}
\usepackage[text={6in,9in},centering]{geometry}

\usepackage[colorlinks,citecolor=red,pagebackref,hypertexnames=false]{hyperref}

\newtheorem{thm}{Theorem}[section]
\newtheorem{lem}[thm]{Lemma}

\theoremstyle{remark}
\newtheorem*{rem}{Remark}

\numberwithin{equation}{section}

\newcommand{\R}{{\mathbb R}}
\newcommand{\Z}{{\mathbb Z}}

\def\wdt{\widehat}
\def\hatp{\wdt{p}}

\def\g{\mathcal{G}}

\newcommand{\dimF}{\dim_{\mathrm F}}

\def\leb{\mathcal{L}}
\newcommand{\dist}{{\rm dist \,}}
\newcommand{\real}{{\rm Re \,}}

\begin{document}

\title[Fourier dimension and decay of Takagi--van der Waerden functions]{Fourier dimension and decay of graphs of Takagi--van der Waerden functions}


\author{Lai Jiang}
\address{School of Science, Shanghai Maritime University, Shanghai 201306}
\email{jianglai@shmtu.edu.cn}


\date{}

\begin{abstract}

For each integer $r \geq 2$, let $T_r$ be the Takagi--van der Waerden function defined by
$$
	T_r(x) := \sum_{k=0}^{\infty} \frac{1}{r^k} \phi(r^k x), \qquad x \in [0,1],
$$
where $\phi(x)$ denotes the distance from $x$ to the nearest integer.
We prove that the graph of $T_r$ has Fourier dimension zero.
Moreover, its natural measure $\mu_r$ has sharp Fourier decay of order $(\log|\cdot|)^{-1/2}$.

\end{abstract}
\maketitle


\section{Introduction}

In 1903, Takagi~\cite{T03} gave an example of a continuous nowhere differentiable function,
$$
T(x):=\sum_{k=0}^{\infty}\frac{1}{2^k}\phi(2^k x),\qquad x\in[0,1],
$$
where $\phi(x):=\dist(x,\Z)$. For surveys of the Takagi function, see Allaart and Kawamura~\cite{AK11} and Lagarias~\cite{L12}.

For each integer $r\geq2$, the Takagi--van der Waerden function of base $r$ is defined by
$$
T_r(x):=\sum_{k=0}^{\infty}\frac{1}{r^k}\phi(r^kx),\qquad x\in\R.
$$
The cases $r=2$ and $r=10$ give the functions of Takagi and van der Waerden, respectively. We write
$$
\g T_r:=\{(x,T_r(x)):x\in[0,1]\}.
$$
It has been shown~\cite{AK11,J25} that
\begin{equation}\label{eq:dim-HBA}
	\dim_{\mathrm H}(\g T_r) = \dim_{\mathrm B}(\g T_r) = \dim_{\mathrm A}(\g T_r)=1.
\end{equation}
Fraser, Orponen and Sahlsten~\cite{FOS14} proved that the graph of any real-valued function on $[0,1]$ has Fourier dimension at most one.
In view of \eqref{eq:dim-HBA}, it is natural to ask whether the Fourier dimension of $\g T_r$ attains this upper bound.
In other words, is $\g T_r$ a Salem set?

For a Borel probability measure $\mu$ on $\R^d$, write
$$
	\wdt\mu(\xi) := \int_{\R^d} e^{-2\pi i\xi\cdot x} d\mu(x), \qquad \xi \in \R^d.
$$
Following Mattila~\cite[Definition~3.12]{M15}, we define the Fourier dimension of a nonempty Borel set $E \subset \R^d$ by
$$
	\dimF E := \sup\{s \in [0,d]: \exists \mu,\ \operatorname{supp}\mu \subset E,\ |\wdt\mu(\xi)| \lesssim (1+|\xi|)^{-\frac{s}{2}} \quad \forall \xi \in \R^d\},
$$
where $\mu$ is a Borel probability measure and the implicit constant is independent of $\xi$.

A weaker question is whether $\g T_r$ has positive Fourier dimension.
Li and Sahlsten~\cite{LS20} established polynomial Fourier decay for a class of self-affine measures, showing that their supports have positive Fourier dimension.
The graph of $T_r$ over $[0,1/2]$ is a self-affine set.
However, it is easy to verify that the corresponding iterated function system does not satisfy their hypotheses.

Even if $\dimF(\g T_r)=0$, one may still ask whether $\g T_r$ supports a probability measure whose Fourier transform tends to zero at infinity.
Fraser, Orponen and Sahlsten~\cite[Theorem~1.2]{FOS14} showed that the graph of a Baire generic continuous function on $[0,1]$ supports no such measure.
Feng and Yi~\cite{FY26} recently studied when the Fourier transform of a homogeneous self-affine measure tends to zero at infinity.
For further results on Fourier dimension and Fourier decay, see, e.g.,~\cite{BKS24,CLS25,CHQW24,HY23,LQT25} and the references therein.

We now consider the natural measure $\mu_r$ on $\g T_r$, the image of Lebesgue measure on $[0,1]$ under the map $x \mapsto (x,T_r(x))$.
The Fourier transform of $\mu_r$ is given by
$$
	\wdt\mu_r(\xi,\eta) = \int_0^1 e^{-2\pi i(\xi x+\eta T_r(x))} dx, \qquad (\xi,\eta) \in \R^2.
$$
Does $\wdt\mu_r$ tend to zero at infinity, and if so, how fast?

\begin{thm}\label{thm:main}
For every integer $r \geq 2$,
$$
	\dimF(\g T_r)=0.
$$
Nevertheless, the natural measure $\mu_r$ satisfies
$$
	0 < \limsup_{ |(\xi,\eta)| \to \infty }(\log|(\xi,\eta)|)^{\frac{1}{2}} |\wdt\mu_r(\xi,\eta)| < \infty.
$$
\end{thm}

We prove the first assertion in Section~\ref{sec2} and the second in Section~\ref{sec3}.
The main difficulty in proving the first assertion is that we have no control over the mass distribution of a probability measure $\mu$.
All we know is that $\mu$ is supported on $\g T_r$.
We therefore reduce the problem to the construction of suitable test functions depending only on the geometry of the graph.

For the natural measure $\mu_r$, however, we know exactly how the mass is distributed.
The function $T_r$ has a recursive structure on $r$-adic intervals.
We use this structure to relate the oscillatory integrals over different intervals and thereby determine the sharp rate of Fourier decay of $\mu_r$.

\section{Fourier dimension of the graph}\label{sec2}

In the remainder of the paper, we fix an integer $r\geq2$.
We also write 
$$
e(t) := e^{-2\pi i t} , \qquad t \in \R.
$$

Our approach is inspired by our earlier work with Ying and Zhang~\cite{JYZ} on the local level sets of $T_r$.
In that work, the affine structure of the graph led us to a natural coding of the subintervals.
We adopt the same viewpoint to prove both assertions of Theorem~\ref{thm:main}.

\begin{lem}\label{lem:2-1}
Let $n \in \Z^+$. If $x \in [0,1]$ and $2r^nx \in \Z$, then $2(r-1)r^nT_r(x) \in \Z$.
\end{lem}
\begin{proof}
Set $j := 2r^nx \in \Z$. For any integer $0\leq k<n$, we obtain
$$
	2(r-1)r^{n-k} \phi(r^k x) = (r-1)\dist( j, 2r^{n-k}\Z)  \in \Z,
$$
since $j$ and the points of $2r^{n-k}\Z$ are integers. Reindexing the remaining terms gives
$$
	2(r-1) \sum_{k=n}^{\infty}r^{n-k} \phi(r^kx) = 2(r-1) T_r\Big(\frac{j}{2}\Big).
$$
If $j$ is even, then the value is zero and the proof is complete.
It follows directly from the definition of $T_r$ that
$$
	T_r\Big(\frac{1}{2}\Big) =
	\begin{cases}
		\frac{1}{2},        &\mbox{if }r \mbox{ is even},\\		
		\frac{r}{2(r-1)},   &\mbox{if }r \mbox{ is odd}.
	\end{cases}
$$
Therefore, if $j$ is odd, then
$$
	2(r-1) T_r\Big(\frac{j}{2}\Big)
	= 2(r-1) T_r\Big(\frac{1}{2}\Big) =
	\begin{cases}
		r-1,&\mbox{if }r\mbox{ is even},\\
		r ,&\mbox{if }r\mbox{ is odd}.
	\end{cases}
$$
Then the proof is complete.
\end{proof}

We next consider points $x$ for which the fractional part of $2r^n x$ is small.

\begin{lem}\label{lem:2-dist}
Let $n\geq 5$ be an integer and $x\in[0,1]$. If $(2r^n x \bmod 1) \leq \frac{1}{32(r-1)n}$, then
$$
	\dist( 2(r-1)r^nT_r(x), \Z) \leq \frac{1}{8}.
$$
\end{lem}
\begin{proof}
Write $ j := \lfloor 2r^n x\rfloor$ and $x_0 := j/(2r^n)$.
Let $ t := 2r^nx-j $.
Then $t \in [0,1)$ and $x-x_0 = t / (2r^n)$. 
Since $2r^nx_0 = j$, Lemma~\ref{lem:2-1} gives $2(r-1) r^n T_r(x_0) \in \Z$.
Write 
$$
	w := 2(r-1)r^nT_r(x) \bmod 1.
$$
Then
\begin{equation}\label{eq:tmp-1}
	\dist(w,\Z) = \dist( 2(r-1) r^n T_r(x) , \Z)
	\leq 2(r-1) r^n  |T_r(x) - T_r(x_0) |.
\end{equation}
For any $u,v \in [0,1]$, the $1$-Lipschitz property of $\phi$ gives
$$
	\sum_{k=0}^{2n-1} \frac{1}{r^k} |\phi(r^k u)-\phi(r^k v)| \leq \sum_{k=0}^{2n-1} |u-v| = 2n|u-v|.
$$
On the other hand, 
$$
	0 \leq \sum_{k=2n}^{\infty} \frac{1}{r^k}\phi(r^k u)
	\leq \sum_{k=2n}^{\infty} \frac{1}{2 r^k}
	= \frac{r^{1-2n}}{2(r-1)}.
$$
Combining the two estimates gives
$$
	\big| T_r(x)-T_r(x_0) \big| 
	\leq 2n | x - x_0 | + \frac{r^{1-2n}}{2(r-1)}
	\leq 2n\frac{t}{2r^n} + \frac{r^{1-2n}}{2(r-1)}.
$$
The hypothesis gives $r \geq 2$, $n \geq 5$ and $ 0 \leq t \leq (32(r-1)n)^{-1}$.
By \eqref{eq:tmp-1}, we obtain
$$
\dist(w,\Z)\leq 2(r-1)nt+r^{1-n} \leq \frac{1}{16} + \frac{1}{16} = \frac{1}{8}.
$$
\end{proof}

We use the Fej\'er kernel with period $1$; see \cite[p.~12]{K04} and \cite[Chapter~2, Lemma~5.1]{SS03}. For $N\in\Z^+$ and $u\in\R$, it is given by
\begin{equation}\label{eq:fejer-def}
	K_N(u) 
	:= \frac{1}{N}\bigg|\sum_{k=0}^{N-1} e(-ku) \bigg|^2
	=\sum_{m=1-N}^{N-1} \frac{N-|m|}{N} e(-mu).
\end{equation}
The first expression shows that $K_N$ is nonnegative, and the second implies
$$\int_0^1 K_N(u) du=1.$$

For each integer $n\geq5$, set $\delta_n:=\frac{1}{32(r-1)n}$ and $M_n:=16\delta_n^{-2}$. For any $t,w\in\R$, define
\begin{equation}\label{eq:def-p}
p_n(t,w):=K_{M_n}\Big(t-\frac{\delta_n}{2}\Big)(1-2\cos(2\pi w))-\frac{1}{4}.
\end{equation}

\begin{lem}\label{lem:2-p-non}
For every integer $n\geq5$ and every $x\in[0,1]$,
$$
p_n(2r^nx,2(r-1)r^nT_r(x))\leq0.
$$
\end{lem}
\begin{proof}
Fix $x\in[0,1]$.
Write
$$
	t := 2r^nx \bmod 1, \qquad  w:= 2(r-1)r^nT_r(x) \bmod 1.
$$
Then we have
$$
p_n(2r^nx,2(r-1)r^nT_r(x)) = p_n(t,w) .
$$
If $t\leq \delta_n$, Lemma~\ref{lem:2-dist} gives $\dist(w,\Z)\leq 1/8$, so $\cos(2\pi w)\geq\cos( \pi / 4)> 1/2$. 
Since $K_{M_n}\geq0$, this gives $p_n(t,w)\leq- 1/4$.

Suppose $\delta_n<t<1$. 
Let $u := t- \delta_n / 2$.
Then $ |\sin( \pi u )| \geq 2 \dist( u ,\Z) \geq \delta_n  $ and 
\begin{align*}
	K_{M_n}(u) 
	= \frac{1}{M_n}\Big|\frac{1 - e(-M_n u)}{1 - e(- u)}\Big|^2 
	=\frac{\sin^2(\pi M_n u)}{M_n\sin^2(\pi u)} 
	\leq \frac{ 1 }{M_n\sin^2(\pi u)}
	\leq \frac{1}{ M_n \delta_n^2} .
\end{align*}
Since $M_n\delta_n^2=16$, we obtain
$$
	p_n(t,w) 
	\leq \frac{\max_w \{ 1 - 2\cos(2\pi w) \}  }{16} -\frac{1}{4} = -\frac{1}{16}<0 .
$$
Then the proof is complete.
\end{proof}

\begin{lem}\label{lem:2-hatp}
For every integer $n\geq5$ and every $(a,b)\in\Z^2$, the function $p_n$ in \eqref{eq:def-p} satisfies
$$
	\hatp_n(a,b)=
	\begin{cases}
		\frac{3}{4}, & \mbox{if }(a,b)=(0,0),\\
		 \frac{M_n-|a|}{M_n} e( a\delta_n/2), & \mbox{if }0<|a|<M_n,\quad b=0,\\
 		\frac{|a|-M_n}{M_n} e(a\delta_n/2), & \mbox{if }|a|<M_n,\quad b=\pm1,\\
		0, & \mbox{otherwise}.
	\end{cases}
$$
\end{lem}

\begin{proof}
Set $f(t) := K_{M_n} (t- \delta_n / 2 )$, $g(w) :=1-2\cos(2\pi w)$ and $h(x) := 1$.
Then 
$$ p_n(t,w) = f(t) g(w)-\frac{1}{4} h(t) h(w)  .$$ 
For all $(a,b)\in\Z^2$, we have
\begin{equation}\label{eq:hatp-cal}
	\hatp_n(a,b)
	=\int_0^1 \int_0^1 p_n(t,w) e(at+bw) dt dw
	= \wdt f(a)\wdt g(b) - \frac{1}{4} \wdt h(a)\wdt h(b).
\end{equation}
For every $k\in\Z$, we have
\begin{equation}\label{eq:hath-1-cal}
	\wdt h(k)=\int_0^1 e(kt) dt
	=\begin{cases}
		1, & \quad \mbox{if } k=0,\\
		0, & \quad \mbox{if } k\neq0.
	\end{cases}
\end{equation}
By \eqref{eq:fejer-def} and \eqref{eq:hath-1-cal}, we obtain
$$
	\wdt f(a)=
	\sum_{m=1-M_n}^{M_n-1} \frac{M_n - |m|}{M_n} e(m\delta_n/2) \int_0^1 e( (a-m) t)  dt
	= \begin{cases}
		\frac{M_n-|a|}{M_n}e( a\delta_n/2), & \mbox{if }|a|<M_n,\\
		0, & \mbox{if }|a|\geq M_n.
	\end{cases}
$$
Similarly, $g(w) = 1-e(w)-e(-w)$ gives
\begin{equation}\label{eq:hatg-cal}
	\wdt g(b)=
	\begin{cases}
		1, & \mbox{if }b=0,\\
		-1, & \mbox{if }b=\pm1,\\
		0, & \mbox{if }|b|\geq2.
	\end{cases}
\end{equation}
Substituting these values into \eqref{eq:hatp-cal} gives the desired conclusion.
\end{proof}

To prove the following lemma, we use an argument similar to that of Corso~\cite[Theorem~3.1]{C24}.

\begin{lem}\label{lem:2-low}
Let $r\geq2$ be an integer, and let $\mu$ be a Borel probability measure supported on $\g T_r$.
For every integer $n \geq 5$, there is a nonzero integer pair $(a,b)$ with $|a|<M_n$ and $|b|\leq 1$ such that
$$
	|\wdt\mu (2r^n a,2(r-1) r^n b)| \geq \frac{1}{4M_n}.
$$
\end{lem}
\begin{proof}
Fix an integer $n\geq 5$ and let $p_n$ be the polynomial in \eqref{eq:def-p}.
Let $\nu$ be the image of $\mu$ on $\R^2/\Z^2$ under the map
\begin{equation}\label{eq:key-map-def}
	(x,y) \mapsto (2r^n x \bmod 1, 2(r-1)r^n y \bmod 1).
\end{equation}
By periodicity and Lemma~\ref{lem:2-p-non},
$$
	\int p_n d\nu=\int_{\g T_r}p_n(2r^n x, 2(r-1)r^ny) d\mu(x,y) \leq 0.
$$
The same change of variables for the Fourier exponential gives
\begin{equation}\label{eq:image-cal}
	\wdt\nu(a,b) = \wdt\mu(2r^n a,2(r-1)r^n b),  \qquad a,b\in\Z,
\end{equation}
since subtracting integers from the coordinates does not change the exponential at integer frequencies.

By Lemma~\ref{lem:2-hatp},
$$
	\sum_{(a,b) \in \Z^2\setminus \{(0,0)\}}|\hatp_n(a,b)|
	\leq 3 \sum_{a=1-M_n}^{M_n-1}\frac{M_n-|a|}{M_n}
	= 3 M_n.
$$
Write 
$$\Omega_n := \{ (a,b) \in \Z^2 : |a| <M_n, |b| \leq 1, (a,b) \neq (0,0) \}.$$
Integrating the finite Fourier expansion of $p_n$ gives
$$
	\int p_n d\nu
	=\sum_{(a,b)\in\Z^2} \hatp_n(a,b) \wdt\nu(-a,-b) 
	= \wdt\nu (0,0) \hatp_n (0,0) + \sum_{ (a,b)\in \Omega_n }\hatp_n(a,b) \overline{\wdt\nu(a,b)}.
$$
Thus $\int p_n d\nu\leq0$ gives
$$
	\sum_{(a,b) \in \Omega_n} \hatp_n(a,b)\overline{\wdt\nu(a,b)}
	= \int p_n d\nu- \wdt\nu(0,0) \hatp_n(0,0) 
	= \int p_n d\nu-  \frac{3}{4} \leq -\frac{3}{4}.
$$
Hence,
$$
	\max_{(a,b)\in\Omega_n} \big|\overline{\wdt\nu(a,b)}\big|
	=\max_{(a,b)\in\Omega_n} |\wdt\nu(a,b)|
	\geq \frac{1}{3M_n} \bigg| \int p_n d\nu-\frac{3}{4} \bigg|
	\geq \frac{1}{4M_n}.
$$
By \eqref{eq:image-cal}, there exists $(a,b) \in \Omega_n$ such that
$$
	|\wdt\mu(2r^n a,2(r-1)r^n b)|=|\wdt\nu(a,b)| \geq \frac{1}{4M_n}.
$$
\end{proof}

\begin{proof}[Proof of the first assertion of Theorem~\ref{thm:main}]
Let $\mu$ be a Borel probability measure supported on $\g T_r$.
Since $M_n = 2^{14}(r-1)^2 n^2$ and the frequencies in Lemma~\ref{lem:2-low} have norm at least $2r^n$, 
$\mu$ cannot have polynomial Fourier decay of any positive order.
Hence $\dimF(\g T_r)=0$.
\end{proof}

The preceding proof gives a lower bound of order $(\log|(\xi,\eta)|)^{-2}$ for $|\wdt\mu (\xi,\eta)|$ along a sequence of frequencies tending to infinity.
We now improve this bound to $(\log|(\xi,\eta)|)^{-1}$.

For each integer $n \geq 5$, define $q_n$ on $\R^2$ by
\begin{equation}\label{eq:def-ql}
	q_n(t,w):=
	\begin{cases}
		\Big(1-\cos\big(\frac{2\pi t}{\delta_n}\big)\Big)(1-2\cos(2\pi w)), &\mbox{if }(t\bmod 1)\leq\delta_n,\\
		0,&\mbox{otherwise}.
	\end{cases}
\end{equation}

\begin{lem}\label{lem:2-up-q}
Let $q_n$ be defined by \eqref{eq:def-ql}. For all sufficiently large $n$,
$$
	\sum_{(a,b)\in\Z^2}|\wdt q_n(a,b)|\leq32,\qquad
	\sum_{(a,b)\in\Z^2: |a|>n^2}|\wdt q_n(a,b)|\leq\frac{\delta_n}{2}.
$$
\end{lem}

\begin{proof}
Let $\psi(x):=1-\cos(2\pi x)$ for $x\in[0,1]$ and $\psi(x):=0$ otherwise.
For all $(a,b)\in\Z^2$, a calculation similar to \eqref{eq:hatp-cal} gives
\begin{align*}
	\wdt q_n(a,b)
	&= \int_0^1\int_0^1 q_n(t,w) e(at+bw) dt dw\\
	&= \int_0^1\psi \Big(\frac{t}{\delta_n}\Big) e(at) dt \int_0^1 (1-2\cos(2\pi w)) e(bw) dw\\
	&= \delta_n\wdt\psi(\delta_n a) \int_0^1 (1-2\cos(2\pi w)) e(bw) dw.
\end{align*}
For each $a\in\Z$, it follows from \eqref{eq:hatg-cal} that
\begin{equation}\label{eq:cal-tmp-2-6}
	\sum_{b\in\Z}|\wdt q_n(a,b)|
	=\delta_n   |\wdt\psi(\delta_n a) | \sum_{b\in\Z}  \bigg| \int_0^1 (1-2\cos(2\pi w)) e(bw) dw  \bigg|
	=3\delta_n  |\wdt\psi(\delta_n a) |.
\end{equation}
It remains to estimate $|\wdt\psi(\delta_n a)|$.
If $|\xi|\leq1$, then
$$
	|\wdt\psi(\xi)| \leq \int_0^1\psi(x) dx =1 \leq\frac{8}{(1+|\xi|)^3}.
$$
If $1<|\xi| \leq 2$, then we have $|\sin(\pi\xi)| \leq \pi(|\xi|-1)$.
Therefore
$$
	|\wdt\psi(\xi)|
	= \bigg| \int_0^1(1-\cos(2\pi x)) e(\xi x) dx \bigg|
	= \Big|\frac{\sin(\pi\xi)}{\pi\xi(1-\xi^2)} \Big|
	\leq \frac{1}{|\xi|(1+|\xi|)}
	\leq \frac{8}{(1+|\xi|)^3}.
$$
If $|\xi|>2$, then we have $|\sin(\pi\xi)| \leq 1$.
Hence
$$
	|\wdt\psi(\xi)|
	= \Big| \frac{\sin(\pi\xi)}{\pi\xi(1-\xi^2)} \Big|
	\leq \frac{1}{\pi|\xi|(|\xi|-1)(|\xi|+1)}
	\leq \frac{9}{\pi(1+|\xi|)^3}
	\leq \frac{8}{(1+|\xi|)^3}.
$$
By~\eqref{eq:cal-tmp-2-6}, for every $a\in\Z$,
$$
	\sum_{b\in\Z}| \wdt q_n(a,b)|
	=3\delta_n |\wdt\psi(\delta_n a)|
	\leq \frac{24\delta_n}{(1+\delta_n|a|)^3}.
$$
Notice that
$$
	\sum_{s \in\Z^+} \frac{ \delta_n }{(1+\delta_n s)^3}
	\leq  \sum_{s \in\Z^+}   \int_{(s-1)\delta_n}^{s \delta_n} \frac{1}{(1+x)^3} dx 
	= \int_{0}^{\infty} \frac{1}{(1+x)^3} dx 
	= \frac{1}{2}.
$$
We obtain $\delta_n \leq  1/3$ by definition.
Therefore, summing over $ a\in \Z$, 
$$
	\sum_{(a,b)\in\Z^2} |\wdt q_n(a,b)|
	\leq \sum_{a\in\Z} \frac{ 24 \delta_n }{(1+\delta_n|a|)^3}
	= 24 \delta_n + 2 \sum_{a\in\Z^+} \frac{ 24 \delta_n }{(1+\delta_n a)^3}
	\leq 24 \delta_n +24\leq 32.
$$
In particular,
$$
	\sum_{(a,b)\in\Z^2: |a|>n^2} |\wdt q_n(a,b)|
	\leq 2 \sum_{a\in\Z:  a>n^2} \frac{24}{ \delta_n^2  |a|^3}
	\leq \frac{48}{\delta_n^2} \int_{n^2}^\infty  \frac{1}{ x^3} dx
	= \frac{24 }{\delta_n^2n^4}.
$$
Since $\delta_n^3n^4 \to \infty$ as $n \to \infty$, we have $ 24/(\delta_n^2n^4) \leq \delta_n / 2$ for all sufficiently large $n$.
We thus obtain the desired result.
\end{proof}

\begin{thm}\label{thm:vice}
For every integer $r\geq2$, there exists a constant $c_r>0$ such that every Borel probability measure $\mu$ supported on $\g T_r$ satisfies
$$
	\limsup_{|(\xi,\eta)| \to \infty } (\log|(\xi,\eta)|) |\wdt\mu(\xi,\eta)| \geq c_r.
$$
\end{thm}

\begin{proof}
Choose an integer $n_r\geq5$ such that both estimates in Lemma~\ref{lem:2-up-q} hold for all $n\geq n_r$.
Fix an integer $n\geq n_r$.
Since $\delta_n^{-1}$ is an integer, $q_n$ is continuous and $1$-periodic in each variable.
By Lemma~\ref{lem:2-up-q}, its Fourier series converges absolutely and uniformly to $q_n$. Thus
$$
	q_n(t,w) = \sum_{(a,b)\in\Z^2 } \wdt q_n(a,b) e(-at-bw).
$$
Let $\nu$ be the image of $\mu$ on $\R^2/\Z^2$ under the map defined in \eqref{eq:key-map-def}.
Integrating term by term, we obtain
$$
	\int q_n d\nu
	= \sum_{(a,b)\in\Z^2} \wdt q_n(a,b) \int e(-at-bw) d\nu(t,w)
	= \delta_n + \sum_{ (a,b)\in\Z^2 \setminus\{(0,0)\}}\wdt q_n(a,b) \overline{\wdt\nu (a,b)},
$$
where we used $\wdt q_n(0,0)= \delta_n$ and $\wdt\nu(0,0)=1$.
Set 
$$
	\Lambda_n := \{ (a,b)\in\Z^2 : |a|\leq n^2,\ |b|\leq1,\ (a,b) \neq (0,0) \}.
$$
By \eqref{eq:hatg-cal}, $\wdt q_n(a,b)=0$ for $|b|>1$.
Using $|\wdt\nu|\leq 1$ and Lemma~\ref{lem:2-up-q}, we obtain
$$
	\Big| \sum_{(a,b) \in \Z^2\setminus\{(0,0)\}}  \wdt q_n(a,b)\overline{\wdt\nu(a,b)} \Big|
	\leq   \sum_{(a,b) \in \Z^2\setminus\{(0,0)\}} |\wdt q_n(a,b)| |\wdt\nu(a,b)|
	\leq \frac{\delta_n}{2} + 32\max_{(a,b)\in\Lambda_n}|\wdt\nu(a,b)|.
$$

By \eqref{eq:def-ql}, $q_n(t,w)=0$ for $\delta_n \leq t<1$.
For points $(t,w)$ on the image of the graph with $0\leq t <\delta_n$, Lemma~\ref{lem:2-dist} gives $\dist(w,\Z) \leq 1/8$.
Thus $q_n \leq 0$ on the support of $\nu$ and $\int q_n d\nu\leq0$.
Consequently,
$$
	\delta_n\leq\bigg|\int q_n d\nu-\delta_n\bigg| 
	\leq \frac{\delta_n}{2} + 32 \max_{(a,b)\in\Lambda_n} |\wdt\nu(a,b)|.
$$
By \eqref{eq:image-cal}, we obtain
$$
\max_{(a,b)\in\Lambda_n}|\wdt\mu(2r^n a,2(r-1)r^n b)|=\max_{(a,b) \in \Lambda_n}|\wdt\nu (a,b)|
\geq \frac{\delta_n}{64}=\frac{1}{2^{11} (r-1)n}.
$$
Thus for every $n\geq n_r$ there exists a frequency $(\xi,\eta)$ with $|(\xi,\eta)|\geq 2r^n$ such that
$$
	(\log|(\xi,\eta)|) | \wdt\mu(\xi,\eta)| 
	\geq \frac{ \log|(\xi,\eta)| }{2^{11} (r-1)n}
	\geq \frac{ \log r }{2^{11} (r-1)}.
$$
Letting $n \to \infty$ gives the result with $c_r := \frac{\log r}{2^{11} (r-1)}$.
\end{proof}

The lower bound in Theorem~\ref{thm:vice} is compatible with Fourier decay at infinity. We now determine the sharp rate of decay for the natural measure $\mu_r$.

\section{Sharp logarithmic decay for the natural measure}\label{sec3}
\subsection{The lower bound}

For $n\in\Z^+$, let
$$
	T_{r,n}(x):=\sum_{k=0}^{n-1}\frac{1}{r^k}\phi(r^kx)
$$
and denote its right derivative by $D_n(x)$. 
Set $T_{r,0}(x) := 0$ and $ D_0 (x) :=0$.
The sequence $\{D_n(x)\}$ also plays a role in the study of local level sets of $T_r$; see~\cite{JYZ,LM12}.
Allaart~\cite[Lemma~3.2]{A14} showed that the sequence $\{D_n(x)\}$ is a correlated random walk under Lebesgue measure.

It follows from Jiang, Ying and Zhang~\cite[Lemma~2.6]{JYZ} and symmetry that $T_{r,n}$ is affine on each interval
$$
	\Big[\frac{j-1}{2r^n},\frac{j}{2r^n}\Big],\qquad n\geq0,\quad 1\leq j\leq2r^n.
$$
Since $T_{r,n+1}(x) = T_{r,n}(x) + \phi(r^nx) / r^n$, taking right derivatives gives
\begin{equation}\label{eq:lls-slopes}
	D_{n+1}(x)
	= D_n(x) + (-1)^{j-1}
	= D_n\Big(\frac{j-1}{2r^n}\Big) + (-1)^{j-1}, \qquad x \in \Big[ \frac{j-1}{2r^n},\frac{j}{2r^n} \Big).
\end{equation}

For each integer $n \geq 0 $, set
$$
	L_n(t) := \frac{1}{r^n}\sum_{j=0}^{r^n-1} e\Big( t D_n\Big(\frac{j}{r^n}\Big)\Big),  \qquad t \in \R.
$$
Notice that $L_n(-t) = \overline{L_n(t)}$ for every $t \in \R$.

\begin{lem}\label{lem:3-hatmu}
For every $n\in\Z^+$,
$$
	\wdt\mu_r(0,r^n) = 2\int_0^{\frac{1}{2}} e(T_r(t)) L_n(t) dt.
$$
\end{lem}
\begin{proof}
For $0\leq j<r^n$, we apply \eqref{eq:lls-slopes} on the interval with index $2j+1$.
Using the identity
\begin{equation}\label{eq:takagi-tail}
	T_r(x) = T_{r,n}(x)+\frac{1}{r^n} T_r(r^nx)
\end{equation}
and the periodicity of $T_r$, we obtain
$$
	r^n T_r\Big(\frac{j+t}{r^n}\Big)
	=r^nT_{r,n}\Big(\frac{j}{r^n}\Big) + t D_n\Big(\frac{j}{r^n}\Big) + T_r(t) , \qquad 0\leq t\leq 1/2.
$$
Moreover, $r^n T_{r,n}( j /r^n) \in \Z$.
By symmetry and using $x= (j+t) /r^n$, we obtain
\begin{align*}
	\wdt\mu_r(0,r^n)
	&= 2\sum_{j=0}^{r^n-1} \int_{\frac{j}{r^n}}^{\frac{2j+1}{2r^n}}  e(r^nT_r(x))  dx\\
	&= 2\int_0^{\frac{1}{2}} e(T_r(t)) \frac{1}{r^n} \sum_{j=0}^{r^n-1} e\Big(t D_n\Big(\frac{j}{r^n}\Big)\Big)   dt\\
	&= 2\int_0^{\frac{1}{2}} e(T_r(t)) L_n(t)  dt.\qedhere
\end{align*}
\end{proof}

\begin{lem}
For every $n\in\Z^+$ and $t \in [0,1/4]$,
\begin{equation}\label{eq:bord-Ln}
	|L_n(t)| \leq e^{-nt^2}.
\end{equation}
\end{lem}

\begin{proof}
Let $0\leq j<r^n$ and $0\leq k<r$. If $2k<r$, then \eqref{eq:lls-slopes} with index $2j+1$ gives
$$
	D_{n+1}\Big(\frac{rj+k}{r^{n+1}}\Big)=D_n\Big(\frac{j}{r^n}\Big)+1.
$$
If $2k \geq r$, we replace $j$ by $r^n-1-j$. 
By \eqref{eq:lls-slopes} and the symmetry of $T_{r,n}$, we obtain
$$
	D_{n+1}\Big(\frac{r(r^n-1-j)+k}{r^{n+1}}\Big)=-D_n\Big(\frac{j}{r^n}\Big)-1.
$$
Thus, by the definition of $L_n$,
$$
	\frac{1}{r^n} \sum_{j=0}^{r^n-1} e\Big(t D_{n+1}\Big(\frac{rj+k}{r^{n+1}}\Big) \Big)
	=\begin{cases}
		e(t)L_n(t),&\mbox{if }2k<r,\\
		e(-t)\overline{L_n(t)},&\mbox{if }2k\geq r.
	\end{cases}
$$
Since every integer $0\leq m<r^{n+1}$ can be written uniquely as $m=rj+k$ with $0\leq j<r^n$ and $0\leq k<r$, we obtain
$$
	L_{n+1}(t)
	= \frac{1}{r} \sum_{k=0}^{r-1} \frac{1}{r^n} \sum_{j=0}^{r^n-1} e\Big(tD_{n+1}\Big( \frac{rj+k}{r^{n+1}}\Big) \Big)
	= \frac{1}{r} \Big( \Big\lceil\frac{r}{2}\Big\rceil e(t) L_n(t) + \Big\lfloor \frac{r}{2} \Big\rfloor e(-t)\overline{L_n(t)}\Big).
$$
For the rest of this section, write $\rho:= \lceil r/2 \rceil /r$. Then $\rho \in [1/2,2/3] $ and
\begin{equation}\label{eq:Ln-rec}
	L_{n+1} (t) = \rho e(t) L_n(t) + (1-\rho) e(-t) \overline{L_n(t)}, \qquad n\geq0,\quad t\in\R.
\end{equation}
Applying \eqref{eq:Ln-rec} twice, we obtain
$$
	L_{n+2}(t) = (\rho^2 e(2t) + ( 1-\rho)^2) L_n(t) + \rho(1-\rho) (1+e(-2t)) \overline{L_n(t)}.
$$
By the triangle inequality, we obtain
\begin{equation}\label{eq:Ln-rec-2}
	|L_{n+2}(t)| \leq (1 - 2\rho(1-\rho) (1-|\cos(2\pi t)|)) |L_n(t)|.
\end{equation}
Since $\rho \in [1/2,2/3] $,
$$
	1- 2\rho(1-\rho) (1-|\cos(2\pi t)|)
	\leq 1- \frac{4}{9} (1-|\cos(2\pi t)|)
	\leq 1- \frac{2}{9} \sin^2(2\pi t)
	\leq e^{-\frac{2}{9} \sin^2(2\pi t)}.
$$
Moreover, $L_0(t)=1$ and
$$
	|L_1(t)|^2 = 1-4\rho (1-\rho) \sin^2(2\pi t) \leq e^{-\frac{8}{9} \sin^2(2\pi t)}.
$$
Combining these estimates with \eqref{eq:Ln-rec-2}, we obtain by induction
$$
	|L_n(t)|\leq e^{-\frac{n}{9} \sin^2(2\pi t)} \leq e^{-nt^2},
$$
where the last inequality follows from $\sin(2\pi t) \geq 4t$.
\end{proof}

\begin{lem}\label{lem:3-limit-L}
For every $u\in\R$,
$$
	\lim_{n\to\infty} L_n\Big(\frac{u}{\sqrt{n}}\Big) = e^{-\frac{2\rho\pi^2}{1-\rho}u^2}.
$$
\end{lem}
\begin{proof}
We first fix $t \in [-1 /12, 1 / 12]$ and derive a recurrence for $L_n(t)$. 
By~\eqref{eq:Ln-rec} and its complex conjugate, we obtain
$$
	\rho L_{n+1}(t) - (1-\rho) \overline{L_{n+1}(t)} = (2\rho-1) e(t) L_n(t).
$$
Substituting into \eqref{eq:Ln-rec} at $n+1$, we obtain
$$
	L_{n+2}(t) = 2\rho \cos(2\pi t) L_{n+1}(t) - (2\rho-1) L_n(t).
$$
The characteristic equation is
$$
	z^2 - 2 \rho \cos(2\pi t) z + 2\rho-1=0.
$$
Since $\rho \in [1/2,2/3] $, it is easy to verify that there are two nonnegative real roots of this equation, counted with multiplicity. Denote them by $z_1(t)$ and $z_2(t)$, with $z_1(t)\geq z_2(t)$.

For simplicity, we temporarily omit the argument $t$. By Vieta's formulas,
$$
	0 = L_{n+2}-(z_1+z_2) L_{n+1} + z_1z_2L_n
	= (L_{n+2}-z_1L_{n+1}) - z_2 (L_{n+1}-z_1L_n).
$$
Since $L_0\equiv1$, we obtain by iteration
$$
	L_{n+1} - z_1 L_n 
	= z_2(L_n-z_1 L_{n-1})
	=\cdots = z_2^n (L_1-z_1L_0)
	= z_2^n(L_1-z_1).
$$
Thus
$$
	L_n-z_1^n 
	= (L_n-z_1L_{n-1}) + z_1 (L_{n-1}-z_1^{n-1})
	=\cdots = \sum_{k=0}^{n-1}z_1^{n-1-k}(L_{k+1}-z_1L_k).
$$
Substituting for $L_{k+1}-z_1L_k$, we obtain
\begin{equation}\label{eq:Ln-rec-3}
	L_n - z_1^n
	= \sum_{k=0}^{n-1} z_1^{n-1-k} z_2^k(L_1-z_1)
	= (L_1-z_1) \sum_{k=0}^{n-1} z_1^{n-1-k}z_2^k.
\end{equation}
Since $(z_2)^2 \leq z_1z_2 = 2\rho-1 \leq 1/3$, we have $z_2< 2/3$. 
Moreover, evaluating the characteristic polynomial at $z=1$ gives
\begin{equation}\label{eq:Ln-root-vieta}
	(1-z_1)(1-z_2)=2\rho(1-\cos(2\pi t))\geq0,
\end{equation}
which implies $z_1\leq1$. By \eqref{eq:Ln-rec-3}, we obtain
$$
	|L_n-z_1^n|
	=|L_1-z_1| \sum_{k=0}^{n-1} z_1^{n-1-k}z_2^k
	\leq |L_1-z_1| \sum_{k=0}^{n-1} \Big(\frac{2}{3}\Big)^k
	\leq 3|L_1-z_1|.
$$

Now fix $u\in\R$ and take $t = u /{\sqrt{n}}$ for all sufficiently large $n$. 
Since $L_1(0) = z_1(0)=1$, we obtain
$$
	\lim_{n\to\infty} \Big(L_n\Big(\frac{u}{\sqrt{n}}\Big) - z_1\Big(\frac{u}{\sqrt{n}}\Big)^n\Big) =0.
$$
To compute the limit of $z_1( u /{\sqrt{n}})^n$, we use \eqref{eq:Ln-root-vieta} to obtain
$$
	\lim_{n\to\infty} n\Big(1-z_1\Big(\frac{u}{\sqrt{n}}\Big)\Big)
	= \lim_{n\to\infty} \frac{ 2\rho n (1 - \cos(\frac{2\pi u}{\sqrt{n}})) }{ 1-z_2(\frac{u }{\sqrt{n}}) }
	= \lim_{n\to\infty} \frac{ 2\rho n \cdot \frac{1}{2}(\frac{2\pi u }{\sqrt{n}})^2 }{ 1-z_2(0) }
	= \frac{2\rho\pi^2}{1-\rho} u^2.
$$
Thus
$$
	\lim_{n\to\infty}L_n\Big(\frac{u}{\sqrt{n}}\Big)
	= \lim_{n\to\infty} z_1\Big(\frac{u}{\sqrt{n}}\Big)^n
	= \lim_{n\to\infty} \Big( 1 - \frac{2\rho \pi^2 u^2}{(1-\rho)n} + o\Big(\frac{1}{n}\Big)  \Big)^n
	= e^{ -\frac{2\rho\pi^2}{1-\rho} u^2 }.
$$
\end{proof}

\begin{lem}\label{lem:3-limit-mu-seq}
For every integer $r\geq2$,
$$
	\lim_{n\to\infty}\bigg(
	\sqrt{n} \wdt\mu_r(0,r^n) - \Big(\frac{1-\rho}{2\pi\rho}\Big)^{\frac{1}{2}} \Big(1+(-1)^n e\big( T_r( 1/2) \big) \Big)
	\bigg)=0.
$$
\end{lem}

\begin{proof}
By \eqref{eq:lls-slopes}, $D_n(x)$ and $n$ have the same parity for every $x\in[0,1)$. Thus $e(D_n(x)/2)=(-1)^n$, and hence
$$
	L_n\Big(\frac{1}{2}-t\Big)=(-1)^n\overline{L_n(t)}.
$$
Splitting the integral in Lemma~\ref{lem:3-hatmu} at $ 1/4 $ and using the above identity, we obtain
$$
	\wdt\mu_r(0,r^n)
	= 2 \int_0^{\frac{1}{4}} e( T_r(t) ) L_n(t) dt
	  + 2(-1)^n \int_0^{\frac{1}{4}} e\Big(T_r\Big(\frac{1}{2}-t\Big)\Big) \overline{L_n(t)} dt.
$$
Letting $u=\sqrt{n} t$ in the first integral, we obtain
$$
	2 \sqrt{n}\int_0^{\frac{1}{4}} e(T_r(t))L_n(t) dt
	= 2\int_0^{\frac{\sqrt{n}}{4}} e\Big(T_r\Big(\frac{u}{\sqrt{n}}\Big)\Big) L_n\Big(\frac{u}{\sqrt{n}}\Big) du
	= 2 \int_0^\infty f_n(u) du,
$$
where
$$
	f_n(u):=
	\begin{cases}
		e\big( T_r ( u /\sqrt{n}  )\big) L_n( u /\sqrt{n} ), &\mbox{if } 0\leq u\leq \sqrt{n}/{4},\\
		0,& \mbox{if }  u>\sqrt{n}/{4}.
	\end{cases}
$$
We will apply the dominated convergence theorem to the sequence $\{f_n\}_{n\geq1}$.

Fix $u\geq0$. For all sufficiently large $n$, we have $u\leq \sqrt{n}/4$. 
Hence, by Lemma~\ref{lem:3-limit-L},
$$
	\lim_{n\to\infty}f_n(u)
	= \lim_{n\to\infty} e\Big(T_r\Big(\frac{u}{\sqrt{n}}\Big)\Big) \lim_{n\to\infty} L_n\Big(\frac{u}{\sqrt{n}}\Big)
	= e( T_r(0) ) e^{ -\frac{2\rho\pi^2}{1-\rho} u^2 }
	= e^{-\frac{2\rho\pi^2}{1-\rho}u^2}.
$$
Moreover, by \eqref{eq:bord-Ln}, $|f_n(u)|\leq e^{-u^2}$ for all $u\geq0$ and $n\geq1$. Since $e^{-u^2}\in L^1(\R)$, we conclude that
$$
	\lim_{n\to\infty}2\int_0^\infty f_n(u) du
	=2 \int_0^\infty e^{-\frac{2\rho\pi^2}{1-\rho}u^2} du
	= \Big(\frac{1-\rho}{2\pi\rho}\Big)^{\frac{1}{2}}.
$$
Since the limit in Lemma~\ref{lem:3-limit-L} is real, the same argument gives
$$
	\lim_{n\to\infty} 2\sqrt{n} \int_0^{\frac{1}{4}} e\Big( T_r\Big(\frac{1}{2}-t \Big) \Big) \overline{L_n(t)}  dt
	=\Big( \frac{1-\rho}{2\pi\rho} \Big)^{\frac{1}{2}} e\Big( T_r\Big(\frac{1}{2}\Big) \Big).
$$
Combining these estimates gives the result.
\end{proof}

Lemma~\ref{lem:3-limit-mu-seq} immediately yields the following lower bound.

\begin{lem}\label{lem:3-lower}
For every integer $r\geq2$,
$$
	\limsup_{|(\xi,\eta)|\to\infty} (\log|(\xi,\eta)|)^{\frac{1}{2}}  |\wdt\mu_r(\xi,\eta)| > 0.
$$
\end{lem}
\begin{proof}
For every $n\in\Z^+$, set $(\xi_n,\eta_n):=(0,r^{2n+1})$. 
Then $\lim_{n\to\infty}|(\xi_n,\eta_n)|=\infty$. 
By Lemma~\ref{lem:3-limit-mu-seq}, we obtain
\begin{align*}
	& \limsup_{ |(\xi,\eta)|\to\infty } (\log|(\xi,\eta)|)^{\frac{1}{2}} |\wdt\mu_r(\xi,\eta)|\\
	\geq & \limsup_{n\to\infty} (\log|(\xi_n,\eta_n)|)^{\frac{1}{2}} |\wdt\mu_r (\xi_n,\eta_n)|\\
	=& \lim_{n\to\infty} (\log r^{2n+1})^{\frac{1}{2}} |\wdt\mu_r(0,r^{2n+1})|\\
	=& \Big( \frac{(1-\rho)\log r}{2\pi\rho} \Big)^{\frac{1}{2}}\Big| 1-e\Big( T_r\Big(\frac{1}{2}\Big )\Big) \Big|.
\end{align*}
Since $\rho\in (0,1)$ and $0 < T_r( 1/2) < 1$, the limit superior is positive.
\end{proof}

\begin{rem}
When $r$ is even, $T_r(1/2)= 1/ 2$. 
By Lemma~\ref{lem:3-limit-mu-seq}, we obtain
$$
	\lim_{n\to\infty} (\log r^{2n})^{\frac{1}{2}} |\wdt\mu_r( 0,r^{2n} )|
	=\Big(\frac{(1-\rho)\log r}{2\pi\rho}\Big)^{\frac{1}{2}} \Big| 1+ e\Big( T_r\Big(\frac{1}{2}\Big) \Big) \Big|
	= 0 .
$$
This explains the choice of the sequence $\{(0,r^{2n+1})\}$ in the preceding proof.
\end{rem}

\subsection{The upper bound}

Let $\leb$ denote Lebesgue measure on $[0,1]$.

\begin{lem}
For every integer $n\geq0$,
\begin{equation}\label{eq:leb-level-dn}
	\max_{k\in\Z}\leb\big\{x\in[0,1]:D_n(x)=k\big\}\leq \frac{4}{\sqrt{n+1}}.
\end{equation}
\end{lem}

\begin{proof}
For $0 \leq n \leq 3$, we have
$$
	\max_{k \in \Z} \leb \big\{ x\in[0,1] : D_n(x)=k \big\}  \leq 1 \leq  \frac{4}{\sqrt{n+1}}.
$$
Suppose that $n \geq 4$. Since $D_n(x) \in [-n,n] \cap \Z$ for all $x \in [0,1]$, we obtain
\begin{equation}\label{eq:tmp-3-6-1}
	\int_0^1 e(tD_n(x)) dx = \sum_{k=-n}^n \leb \big\{ x\in[0,1]:D_n(x)=k \big\} e(kt),\qquad t\in\R.
\end{equation}
For $1\leq j\leq r^n$, let $m_j := \frac{4j-3}{4r^n}$.
In fact, the points $m_j$ and $1-m_j$ are precisely the midpoints of the intervals of the form 
$[\frac{k-1}{2r^n},\frac{k}{2r^n})$ with $1\leq k\leq2r^n$.
Since $ T_{r,n} (1-x) =T_{r,n}(x) $, we have
\begin{equation}\label{eq:tmp-3-6-2}
	D_n (1-m_j ) = -D_n (m_j) = -D_n \Big(\frac{j-1}{r^n}\Big).
\end{equation}
Thus
$$
	\int_0^1 e(tD_n(x)) dx
	= \sum_{j=1}^{2r^n} \int_{\frac{j-1}{2r^n}}^{\frac{j}{2r^n}} e( t D_n(x) ) dx
	= \frac{1}{2r^n}\sum_{j=1}^{r^n} \big( e( t D_n(m_j) ) + e( t D_n(1-m_j) ) \big).
$$
By \eqref{eq:tmp-3-6-2} and the definition of $L_n$, we obtain
$$
	\int_0^1 e(tD_n(x)) dx
	=\frac{1}{r^n} \sum_{j=1}^{r^n} \frac{e( t D_n(m_j) ) + e(-t D_n(m_j) )}{2}
	=\real L_n(t).
$$
By \eqref{eq:hath-1-cal} and \eqref{eq:tmp-3-6-1}, for every $k \in \Z$,
$$
	\leb \big\{ x\in[0,1] : D_n(x)=k \big\}
	=\bigg| \int_0^1 e(-kt)\real L_n(t) dt \bigg|
	\leq \int_0^1|L_n(t)| dt.
$$
Notice that $|L_n|$ is even and $1/2$-periodic. By \eqref{eq:bord-Ln}, we obtain
$$
	\int_0^1 |L_n(t)|  dt
	=4 \int_0^{\frac{1}{4}} |L_n(t)| dt
	\leq 4 \int_0^{\frac{1}{4}} e^{-nt^2} dt
	\leq 4 \int_0^\infty e^{-nt^2} dt
	=2 \sqrt{\frac{\pi}{n}}
	\leq \frac{4}{ \sqrt{n+1} }.
$$
Here we have used the Gaussian integral formula and the fact that $n \geq 4$.
\end{proof}

\begin{lem}\label{lem:polygon}
For every $n\in\Z^+$ and $(\xi,\eta) \in \R^2$ with $|\eta| \geq r^{n-1}$,
$$
	\bigg| \int_0^1 e(\xi x+\eta T_{r,n}(x))  dx\bigg|\leq \frac{96}{\sqrt{n}}.
$$
\end{lem}
\begin{proof}
Set $s := -\xi / \eta$ and define
$$
	H(x) := e(\xi x+\eta T_{r,n}(x) ),\qquad x \in [0,1].
$$
Clearly, $|H(x)|=1$ for every $x\in[0,1]$.
Since $T_{r,n}$ is piecewise affine, $H$ is absolutely continuous and
$$
	H'(x)=-2\pi i\eta(D_n(x)-s)H(x)
$$
for almost every $x\in[0,1]$. We now rewrite $H(x)$ as follows:
$$
	H(x)
	=\frac{H(x) + (D_n(x)-s)^2 H(x) }{1 + (D_n(x)-s)^2}
	=\frac{H(x)}{1 + (D_n(x)-s)^2}-\frac{1}{2\pi i\eta} \frac{ (D_n(x)-s) H'(x)}{1+ (D_n(x)-s)^2}.
$$
Integrating both sides, we obtain
\begin{equation}\label{eq:h-int-div}
	\int_0^1 H(x) dx
	= \int_0^1\frac{H(x)}{1+(D_n(x)-s)^2} dx - \frac{1}{2\pi i\eta} \int_0^1 \frac{D_n(x)-s}{1+(D_n(x)-s)^2} H'(x) dx.
\end{equation}

For $0 \leq k \leq n$, we have $D_k(x) \in \Z$ for every $x \in [0,1]$.
Since $|H|=1$,
$$
	\bigg|\int_0^1 \frac{H(x)}{1 + (D_k(x)-s)^2 } dx\bigg|
	\leq \int_0^1 \frac{dx}{1+(D_k(x)-s)^2}
	= \sum_{v\in\Z} \frac{ \leb\big\{ x\in[0,1] : D_k(x)=v \big\} }{ 1+(v-s)^2 }.
$$
We obtain
$$
	\sum_{v\in\Z}\frac{1}{1+(v-s)^2}
	\leq 2 \sum_{m=0}^\infty \frac{1}{1+m^2}
	\leq 2 + 2\int_0^\infty \frac{du}{1+u^2}
	= 2 + \pi <6.
$$
By~\eqref{eq:leb-level-dn},
\begin{equation}\label{eq:tmp-3-8-1}
	\int_0^1 \frac{dx}{ 1+(D_k(x)-s)^2 }
	\leq \frac{4}{\sqrt{k+1}} \sum_{v\in\Z} \frac{1}{1+(v-s)^2}
	\leq \frac{24}{\sqrt{k+1}}.
\end{equation}

It is difficult to estimate the second integral in \eqref{eq:h-int-div} directly.
We therefore take differences as follows.
$$
	\frac{D_n(x)-s}{1+(D_n(x)-s)^2} = - \frac{s}{1+s^2} + \sum_{k=1}^n V_k(x),
$$
where
$$
	V_k(x):=\frac{D_k(x)-s}{1+(D_k(x)-s)^2} - \frac{D_{k-1}(x)-s}{1+(D_{k-1}(x)-s)^2},\qquad 1\leq k\leq n.
$$
Fix an integer $1\leq k\leq n$. 
For $0\leq j\leq 2r^{k-1}$, let $x_j:= j/ (2r^{k-1})$.
By \eqref{eq:lls-slopes}, $V_k$ is constant on each interval $[x_{j-1}, x_j)$. Since $|H|=1$,
$$
	\bigg| \int_{x_{j-1}}^{x_j} V_k(x) H'(x)  dx \bigg|
	=|V_k(x_{j-1})| \cdot |H(x_j)-H(x_{j-1})|
	\leq 2 |V_k(x_{j-1})|.
$$
Summing over $j$, we obtain
$$
	\bigg| \int_0^1 V_k(x) H'(x) dx \bigg|
	\leq 2 \sum_{j=1}^{2r^{k-1}} |V_k(x_{j-1})|
	= 4r^{k-1} \int_0^1|V_k(x)|  dx.
$$
To estimate the last integral, recall from \eqref{eq:lls-slopes} that 
$|D_k(x) - D_{k-1}(x)| = 1$ for $0 \leq x<1$.
For all $a,b\in\R$ with $|a-b|=1$, the inequality $2|1- a b|\leq 2+ a^2 + b^2$ gives
$$
	\Big| \frac{a}{1+a^2} - \frac{b}{1+b^2} \Big|
	=\frac{ |1-ab| }{ (1+a^2)(1+b^2) }
	\leq \frac{1}{2} \Big(\frac{1}{1+a^2} + \frac{1}{1+b^2} \Big).
$$
Take $a := D_k(x)-s$ and $b := D_{k-1}(x)-s$. 
By integrating and applying \eqref{eq:tmp-3-8-1}, we obtain
$$
	\int_0^1|V_k(x)| dx
	\leq \frac{1}{2}\int_0^1 \Big( \frac{1}{1+(D_k(x)-s)^2} + \frac{1}{1+(D_{k-1}(x)-s)^2} \Big) dx
	\leq  \frac{12}{ \sqrt{k+1}} + \frac{12}{ \sqrt{k}}.
$$
Consequently,
\begin{equation}\label{eq:tmp-3-8-2}
	\bigg|\int_0^1 V_k(x)H'(x) dx\bigg|
	\leq  4r^{k-1} \Big( \frac{12}{ \sqrt{k+1}} +\frac{12}{ \sqrt{k}} \Big)
	\leq \frac{96r^{k-1}}{ \sqrt{k}}.
\end{equation}
For the constant term, we similarly obtain
$$
	\bigg| \int_0^1 \frac{s}{1+s^2} H'(x)  dx \bigg|
	= \frac{|s|}{1+s^2} |H(1)-H(0)|
	\leq \frac{2|s|}{1+s^2}
	\leq 1.
$$
To sum \eqref{eq:tmp-3-8-2} over $k$, we use $n\leq k(n-k+1)$. Then
$$
	\sum_{k=1}^n  \frac{ r^{k-1} }{ \sqrt{ k} }
	\leq  \frac{ r^{n-1} }{ \sqrt{n} } \sum_{k=1}^n\frac{\sqrt{n-k+1}}{r^{n-k}}
	\leq  \frac{ r^{n-1} }{ \sqrt{ n} } \sum_{\ell=0}^\infty \frac{\ell+1}{2^\ell}
	= \frac{ 4r^{n-1} }{ \sqrt{n}}.
$$
Including the constant term, we obtain
$$
	\bigg|\int_0^1\frac{D_n(x)-s}{1+(D_n(x)-s)^2}H'(x) dx\bigg|
	\leq 1+96 \sum_{k=1}^n  \frac{r^{k-1}}{ \sqrt{k} }
	\leq 1+\frac{384 r^{n-1} }{\sqrt{n}}
	\leq \frac{385 r^{n-1} }{\sqrt{n}}.
$$
Combining this estimate with \eqref{eq:tmp-3-8-1} for $k=n$, we obtain from \eqref{eq:h-int-div} that
$$
	\bigg|\int_0^1 H(x) dx\bigg|
	\leq \frac{24}{ \sqrt{n}} + \frac{1}{2\pi|\eta|}\cdot \frac{385 r^{n-1} }{\sqrt{n}} 
	\leq \frac{96}{ \sqrt{n}}.
$$
Here the last inequality follows from $|\eta|\geq r^{n-1}$.
\end{proof}

The following form of Bernstein's theorem follows from the proof in~\cite[Chapter~I, Section~6.3]{K04}.
\begin{lem}[Bernstein]\label{lem:bernstein}
Let $\varphi$ be a $1$-periodic function and let $\alpha\in(1/2,1)$. 
If $|\varphi(x_1)-\varphi(x_2)| \leq L|x_1-x_2|^\alpha$ for some $L>0$ and all $x_1,x_2\in \R$, then there exists a constant $C_\alpha>0$ such that
$$
	\sum_{j\in\Z} |\wdt\varphi(j)| \leq || \varphi ||_\infty+C_\alpha L.
$$
\end{lem}

\begin{lem}\label{lem:3-upper}
There exists a constant $C>0$ such that for every $(\xi,\eta) \in \R^2$,
$$
	|\wdt\mu_r (\xi,\eta)| \leq C\Big( \frac{\log r}{\log(2+|(\xi,\eta)|)} \Big)^{\frac{1}{2}}.
$$
\end{lem}
\begin{proof}
Since $\wdt\mu_r(-\xi,-\eta)=\overline{\wdt\mu_r(\xi,\eta)}$, we may assume that $\eta\geq0$.
Write $R := |(\xi,\eta)|$.
For $R < 4$, we have $2+R < 6 \leq r^3$ and
$$
	| \wdt\mu_r(\xi,\eta) |\leq 1 \leq \Big( \frac{3\log r}{\log(2+R)} \Big)^{\frac{1}{2}}.
$$

Suppose first that $R\geq4$ and $\eta< \sqrt{R}$. 
Then $|\xi| \geq R/2$. 
Set $h := 1 / (2|\xi|)$. 
By the change of variables $t=x+h$, we obtain
$$
	\wdt\mu_r(\xi,\eta)
	= \int_0^1 e(\xi t+\eta T_r(t) ) dt
	= e(\xi h) \int_{-h}^{1-h} e(\xi x+\eta T_r(x+h) ) dx.
$$
Write
$$
	I_1 := \int_{1-h}^1 e( \xi x+\eta T_r(x) ) dx + e(\xi h) \int_{-h}^0 e(\xi x+\eta T_r(x+h)) dx
$$
and
$$
	I_2 := \int_0^{1-h} e(\xi x) \big( e( \eta T_r(x) ) + e( \xi h) e( \eta T_r(x+h) ) \big) dx.
$$
Then $2 \wdt\mu_r (\xi,\eta) = I_1 + I_2$.
Since $|e(t)| = 1$ for every $t \in \R$, we have
$$
	|I_1| \leq \int_{1-h}^1 dx + \int_{-h}^0 dx = 2h.
$$

To estimate $I_2$, we use the H\"older continuity of $T_r$~\cite{AK11,SS90}. 
For all $x_1,x_2\in\R$, we have
\begin{equation}\label{eq:holder-tr}
	| T_r(x_1) - T_r(x_2) |
	\leq \sum_{k=0}^\infty \min \{ |x_1-x_2|,r^{-k} \}
	\leq \sum_{k=0}^\infty\frac{ |x_1-x_2|^{\frac{3}{4}}}{r^{\frac{k}{4}}}
	\leq 8 |x_1-x_2|^{\frac{3}{4}}.
\end{equation}
Since $|e(u)-e(v)|\leq2\pi|u-v|$ for all $u,v\in\R$, we obtain
$$
	|e(\eta T_r(x)) - e(\eta T_r(x+h))|
	\leq 2 \pi \eta| T_r(x)-T_r(x+h)| 
	\leq 16 \pi \eta h^{\frac{3}{4}}.
$$
Notice that $e(\xi h) = -1$. Thus
$$
	|I_2| \leq \int_0^{1-h} |e(\xi x)| |e(\eta T_r(x))-e(\eta T_r(x+h))|  dx
	\leq 16 \pi \eta h^{\frac{3}{4}}.
$$
Notice that $\log(2+R) \leq \sqrt{R}$ for $R \geq 4$. Combining this with the estimates of $|I_1|$ and $|I_2|$, we obtain
$$
	|\wdt\mu_r(\xi,\eta)|
	\leq \frac{|I_1|+|I_2|}{2}
	\leq h + 8 \pi \eta h^{\frac{3}{4}}
	\leq (1+8\pi) R^{-\frac{1}{4}}
	\leq 2(1+8\pi) \Big( \frac{\log r}{\log(2+R)} \Big)^{\frac{1}{2}}.
$$

Now suppose that $R \geq 4$ and $\eta \geq \sqrt{R}$. Choose $n\in\Z^+$ such that $r^{n-1} \leq \eta<r^n$. Define
$$
	\varphi(t) := e\Big( \frac{\eta}{r^n} T_r(t) \Big),  \qquad t\in\R.
$$
Clearly, $\varphi$ is $1$-periodic and $||\varphi||_\infty=1$.
By \eqref{eq:holder-tr} and $\eta<r^n$, we obtain
$$
	| \varphi(x_1) - \varphi(x_2)|
	\leq \frac{2\pi\eta}{r^n} |T_r(x_1)-T_r(x_2)|
	\leq 16\pi |x_1-x_2|^{\frac{3}{4}}.
$$
Applying Lemma~\ref{lem:bernstein} with $\alpha= 3/4$ and $L=16\pi$, we obtain
\begin{equation}\label{eq:hatphi-sum-cal}
	\sum_{j\in\Z} |\wdt \varphi(j)|\leq 1+16\pi C_*,
\end{equation}
where $C_*$ is the corresponding constant in Lemma~\ref{lem:bernstein}.
Thus the Fourier series
$$
	\varphi(r^nx) = \sum_{j\in\Z} \wdt\varphi(j) e(-jr^nx)
$$
converges absolutely and uniformly. 
By \eqref{eq:takagi-tail}, we obtain
$$
	\wdt\mu_r(\xi,\eta)
	=\int_0^1 e(\xi x+\eta T_{r,n}(x)) \varphi(r^n x) dx
	= \sum_{j\in\Z}\wdt\varphi(j) \int_0^1 e( (\xi-jr^n)x + \eta T_{r,n}(x)  ) dx.
$$
Since $\eta \geq r^{n-1}$, by Lemma~\ref{lem:polygon}, we obtain
$$
	|\wdt\mu_r(\xi,\eta)|
	\leq \sum_{j\in\Z} |\wdt\varphi (j)|  \bigg| \int_0^1 e((\xi-jr^n)x + \eta T_{r,n}(x)) dx \bigg|
	\leq \frac{96}{\sqrt{n}} \sum_{j\in\Z}|\wdt\varphi(j)|.
$$
By \eqref{eq:hatphi-sum-cal} and $\log(2+R) \leq 4\log\eta < 4n\log r$, we obtain
$$
	|\wdt\mu_r(\xi,\eta)|
	\leq \frac{ 96 (1+16\pi C_*) }{ \sqrt{ n}}
	\leq 192 (1+16\pi C_*) \Big(\frac{\log r}{\log(2+R)}\Big)^{\frac{1}{2}}.
$$
Taking $C := 192 (1+16\pi C_*)$, we obtain the desired estimate in all three cases.
\end{proof}

\begin{proof}[Proof of the second assertion of Theorem~\ref{thm:main}]
By Lemma~\ref{lem:3-upper}, we have
$$
	\limsup_{ |(\xi,\eta)| \to \infty} (\log|(\xi,\eta)|)^{\frac{1}{2}} |\wdt\mu_r(\xi,\eta)|
	\leq C (\log r)^{\frac{1}{2}} < \infty.
$$
The lower bound follows directly from Lemma~\ref{lem:3-lower}.
\end{proof}

\subsection*{Acknowledgements and AI statement}

During my two years as a postdoctoral researcher at the Hangzhou Institute for Advanced Study, I learned a great deal about Fourier decay and related problems. I am especially grateful to Prof. Yanqi Qiu for his guidance during this period.

I would also like to thank Ting-Ting Ying for the many hours we spent together reading papers, dreaming up wild ideas and producing \sout{flawed} proofs.

A generative AI assistant (GPT-6.0) was used in the course of this research. In our initial discussions in early October, the AI assistant failed to obtain the dimension result. However, it identified the main difficulty as controlling cancellations between contributions from different slope classes. I then described the methods used in my earlier work on the level sets of Takagi functions (joint with Ting-Ting Ying and Yi-Yang Zhang) and on the Assouad dimension of their graphs. Building on these ideas, the AI assistant obtained the main results of this paper. In Section~\ref{sec2}, I replaced the original convolution argument with a more elementary approach based on Fourier series. I have carefully verified and rewritten the proofs and take full responsibility for the contents of this paper.

\medskip

\bibliographystyle{amsplain}

\end{document}